\documentclass[aop,preprint]{imsart}
\RequirePackage{amsthm,amsmath,amsfonts,amssymb,booktabs}
\RequirePackage[numbers]{natbib}
\RequirePackage[colorlinks,citecolor=blue,urlcolor=blue]{hyperref}
\hypersetup{pdftitle={The completion of the exact Rosenthal bound and the transition at the fourth moment},pdfauthor={Xin Chen, Hongwei Hu, Yanqing Hu, Jingzhi Li, Wei Wang, Luzhen Yang}}
\startlocaldefs
\newtheorem{theorem}{Theorem}
\newtheorem{lemma}[theorem]{Lemma}
\newtheorem{proposition}[theorem]{Proposition}

\newcommand{\E}{\mathbb E}
\newcommand{\R}{\mathbb R}

\endlocaldefs
\begin{document}
\begin{frontmatter}
\pdfsubject{Probability preprint}
\title{The completion of the exact Rosenthal bound and the transition at the fourth moment}
\runtitle{The exact Rosenthal bound}
\runauthor{X. Chen et al.}
\begin{aug}
\author[A]{\fnms{Xin}~\snm{Chen}\ead[label=e1]{chenx8@sustech.edu.cn}}
\author[A]{\fnms{Hongwei}~\snm{Hu}\ead[label=e2]{12531170@mail.sustech.edu.cn}}
\author[A]{\fnms{Yanqing}~\snm{Hu}\ead[label=e3]{huyq@sustech.edu.cn}}
\author[B]{\fnms{Jingzhi}~\snm{Li}\ead[label=e4]{li.jz@sustech.edu.cn}}
\author[A]{\fnms{Wei}~\snm{Wang}\ead[label=e5]{12632272@mail.sustech.edu.cn}}
\author[A]{\fnms{Luzhen}~\snm{Yang}\ead[label=e6]{12631208@mail.sustech.edu.cn}}
\address[A]{Department of Statistics and Data Science, Southern University of Science and Technology\printead[presep={,\ }]{e1,e2,e3,e5,e6}}
\address[B]{Department of Mathematics, Southern University of Science and Technology\printead[presep={,\ }]{e4}}
\end{aug}
\begin{abstract}
We complete the determination of the exact Rosenthal bound for sums
of independent centered real random variables for all $p>2$.
The solution involves two distinct formulas, one in terms of a Gaussian
moment and the other in terms of a centered Poisson moment. The two
formulas coincide at $p=4$. By establishing the centered Poisson formula
throughout the remaining interval $4<p<5$, we identify the fourth moment
as the precise transition point between the two extremal regimes.

For $4<p<5$ and $A,B>0$, the supremum of $\E|\sum_i X_i|^p$ over all
such finite families with $\sum_i\E|X_i|^p=A$ and $\sum_i\E X_i^2=B$
is $c_0^p\E|\Pi_\lambda-\lambda|^p$, where $\Pi_\lambda$ is Poisson
with mean $\lambda$ and $c_0^p\lambda=A$, $c_0^2\lambda=B$.
The transition at the fourth moment is also visible in the maximizers
of the associated compensated Poisson problem. At $p=4$ every jump
measure satisfying both moment equalities is extremal. For $4<p<5$
the only maximizers, up to mass at zero, are $\lambda\delta_{c_0}$
and $\lambda\delta_{-c_0}$.

The proof combines Hermite interpolation and contour integration with
a logarithmic moment criterion for comparing the absolute moments of
the sum and difference of two independent centered random variables.
\end{abstract}
\end{frontmatter}
\section{Introduction}

Since Rosenthal~\cite{Rosenthal} established his moment inequality,
much of the work on its sharp form has focused on the best constant
and on the distributions that give rise to extremal moments. A more
precise question is how large the $p$th absolute moment of a sum of
independent centered real random variables can be when we prescribe
both the sum of their variances and the sum of their individual $p$th
absolute moments.

Two formulas emerge from earlier work. In one, Gaussian fluctuations
and rare large jumps contribute separately to the extremal moment.
In the other, a single centered Poisson law accounts for both
contributions. The formulas agree at $p=4$, but this coincidence
alone does not tell us whether the Poisson formula holds immediately
above four for every choice of the two prescribed moments.

We complete the determination of the exact Rosenthal bound for all
$p>2$ by proving the Poisson formula throughout $4<p<5$. This locates
the transition at the fourth moment. In the associated compensated
Poisson problem, the transition is also apparent in the maximizers.
At $p=4$ every jump measure satisfying both moment equalities is
extremal, whereas for $4<p<5$ all nonzero jumps of a maximizer must
have the same size and sign.

Let $\mathbf X=(X_1,\ldots,X_n)$ be a finite family of independent centered
real random variables with finite absolute moments of order $p>2$. Write
\[
 S_{\mathbf X}=\sum_{i=1}^n X_i,\qquad
 A_{\mathbf X}=\sum_{i=1}^n \E|X_i|^p,\qquad
 B_{\mathbf X}=\sum_{i=1}^n \E X_i^2.
\]
Rosenthal's inequality states that
\[
 \E|S_{\mathbf X}|^p\le C_p\max\{A_{\mathbf X},B_{\mathbf X}^{p/2}\},
\]
where $C_p$ is a finite constant depending only on $p$. For the least
such constant, the result of Johnson, Schechtman and Zinn~\cite{JSZ}
gives the order $C_p^{1/p}\asymp p/\log p$ as $p\to\infty$.
For related moment bounds for martingales and sums of independent
random vectors, see Pinelis~\cite{P94,P95}.

The term $A_{\mathbf X}$ accounts for large individual summands,
whereas $B_{\mathbf X}^{p/2}$ reflects the cumulative effect of many
small summands. Fix $A,B>0$ and impose the two conditions
\[
 A_{\mathbf X}=A,\qquad B_{\mathbf X}=B.
\]
Denote the supremum of $\E|S_{\mathbf X}|^p$ over all such families by $M_p^{=}(A,B)$, and let
$M_p^{\le}(A,B)$ be defined analogously with $A_{\mathbf X}\le A$ and
$B_{\mathbf X}\le B$. For $r\ge0$, let $\Pi_r$ denote a Poisson random
variable with mean $r$, with $\Pi_0=0$, and put
\[
 m_p(r)=\E|\Pi_r-r|^p.
\]

Symmetry plays an important role in the fixed-moment problem.
For symmetric summands and $p>4$, Utev~\cite{U} obtained the exact
bound in terms of the difference of two independent Poisson variables
of equal mean. See also Figiel et al.~\cite{F} and Ibragimov and
Sharakhmetov~\cite{IS} for related extremal results.
Without symmetry, the relative signs of the jumps must themselves
be determined.

For even integer exponents, Bestsennaya and Utev~\cite{BU} obtained
the exact fixed-moment bound, and Ibragimov and Sharakhmetov~\cite{S}
determined the best constant in Rosenthal's inequality.
For the third absolute moment, see Pinelis~\cite{P3}.
Pinelis~\cite{P} obtained the exact fixed-moment bounds for
$2<p\le3$ and $p\ge5$.
In particular, for $2<p\le3$,
\[
 M_p^{=}(A,B)=A+B^{p/2}\E|\mathcal N|^p,\qquad \mathcal N\sim N(0,1),
\]
whereas for $p\ge5$,
\[
 M_p^{=}(A,B)=c_0^p\E|\Pi_\lambda-\lambda|^p,
\]
where $c_0$ and $\lambda$ are uniquely determined by
\[
 c_0^p\lambda=A,\qquad c_0^2\lambda=B.
\]
Pinelis~\cite{P} explicitly left open the cases $3<p<4$ and $4<p<5$.

Ivanisvili~\cite{I} proved the first formula for $3\le p\le4$ and
the second for $4<p<5$ when $\lambda$ is sufficiently small or
sufficiently large. It remained to prove the centered Poisson formula
for $4<p<5$ without any restriction on the intensity $\lambda$.
The following theorem settles this case.

\begin{theorem}\label{thm:main}
Let $4<p<5$ and $A,B>0$. With
\[
 c_0=(A/B)^{1/(p-2)},\qquad \lambda=B/c_0^2,
\]
one has
\begin{equation}\label{eq:main}
 M_p^{=}(A,B)=M_p^{\le}(A,B)=c_0^p m_p(\lambda).
\end{equation}
The least constant $C_p$ for which
\[
 \E|S_{\mathbf X}|^p\le C_p\max\{A_{\mathbf X},B_{\mathbf X}^{p/2}\}
\]
holds for every such family is $C_p=m_p(1)$.
\end{theorem}

Together with the results of Pinelis~\cite{P} and Ivanisvili~\cite{I},
Theorem~\ref{thm:main} gives the exact bound for every $p>2$ in the
following form.
\[
 M_p^{=}(A,B)=
 \begin{cases}
 A+B^{p/2}\E|\mathcal N|^p, & 2<p\le4,\\[4pt]
 c_0^p m_p(\lambda), & 4\le p<\infty.
 \end{cases}
\]
For $2<p<4$, the extremal value can be approached by separating the
contributions of a Gaussian component and rare large jumps. For $p>4$,
a single jump size in a compensated Poisson law accounts for both
moment constraints. The two formulas agree at $p=4$, where they give
$A+3B^2$.

The change at $p=4$ is especially clear in the set of maximizers.
Let $W_G$ be a compensated compound Poisson variable
with finite jump measure $G$, as in \eqref{eq:jump}. At $p=4$, the
fourth cumulant identity gives
\[
 \E W_G^4
 =\int_{\R}x^4\,G(dx)+3\left(\int_{\R}x^2\,G(dx)\right)^2
 =A+3B^2
\]
whenever the two moment constraints hold with equality. Thus every
such $G$ is extremal, regardless of the number, sizes or signs of its
jumps. For $4<p<5$, we prove that the only maximizing measures, apart
from an arbitrary mass at zero, are
$\lambda\delta_{c_0}$ and $\lambda\delta_{-c_0}$.

\subsection*{Ideas of the proof}

Our starting point is Utev's comparison with a compound Poisson
law~\cite{U}, in the form given in \cite[Theorem~A]{P}.
For $f(x)=|x|^p$, this step requires convexity of $f$ and $f''$,
which holds throughout the range considered here. The difficulty
arises in determining the support of an optimal jump measure.

In the equal-exponent case $q=p>5$, the proof of
\cite[Proposition~2.9, equation~(72)]{P} uses the fact that, for
$v>0$ and a nondegenerate centered variable $W$ with finite $p$th
moment, the function
\[
 u\longmapsto \E|v+uW|^{p-4}
\]
is strictly increasing for $u\ge0$. For $4<p<5$ this monotonicity
fails even when $W$ takes the values $\pm1$ with equal probabilities.
Indeed, strict concavity of $x^{p-4}$ on the positive half-line gives
\[
 \tfrac12\bigl((v+u)^{p-4}+(v-u)^{p-4}\bigr)<v^{p-4},
 \qquad 0<u<v.
\]

Thus the monotonicity used to rule out two support points of the same
sign fails even for a symmetric two-point law. The restriction $p<5$
plays a second role in our proof. It gives precisely the decay at
infinity needed for the contour integral in Section~\ref{sec:contacts},
which we use to rule out such pairs of points.

To obtain a maximizer, we must account for two possible limiting
behaviors of the jumps. Small jumps can produce a Gaussian component,
while jumps escaping to infinity can still contribute to the $p$th
moment. In Section~3 we compactify the space of jump measures so that
the objective extends continuously and retains both contributions.

The contact inequality for a maximizer then allows us to show that
its support contains at most one point on each
open half-line. By reflection, it suffices to exclude two positive
contacts $c<d$ between the first variation and its majorant.
Their difference $R$, taken as the majorant minus the first variation,
would then vanish together with its derivative at $0,c,d$.
These six conditions lead to a Hermite interpolation problem.
A contour integral relates the strictly positive integral
\[
 \int_{\R}\frac{R(x)}{x^2(x-c)^2(x-d)^2}\,dx
\]
to a fifth divided difference that forces the integral to be
nonpositive. Here the restriction $p<5$ ensures integrability at
infinity, since the integrand is $O(|x|^{p-6})$.

It remains to rule out two jumps of opposite signs. Reversing the sign
of one jump preserves both constraints. We are thus led to compare
$\E|X+Y|^p$ and $\E|X-Y|^p$ for independent, positively scaled centered
Poisson variables $X$ and $Y$. The following transform makes the
comparison possible. For $r>0$, put
$\log_+ r=\max\{\log r,0\}$. For a centered random variable $X$ with
finite $p$th moment, define
\[
 S_X(t)=\E\bigl[X\log_+(|X|/t)\bigr],\qquad t>0,
\]
where the integrand at $X=0$ is set equal to zero.
We show that, for independent centered random variables $X$ and $Y$
with finite $p$th moments, the difference
\[
 \E|X+Y|^p-\E|X-Y|^p
\]
admits an integral representation involving the product of their
logarithmic transforms and a strictly positive kernel. A key result
of the paper is that
\[
 S_{\Pi_\lambda-\lambda}(t)\ge0\qquad\text{for all }\lambda,t>0.
\]
It follows that two nonzero Poisson jump components with opposite signs
cannot be extremal. The moment constraints then uniquely determine the
remaining jump size and intensity, up to reflection.

The same argument applies more generally to independent centered
variables $X$ and $Y$. If either variable is symmetric, $\E|X+Y|^p=\E|X-Y|^p$.
For asymmetric variables, Lemma~\ref{lem:orientation} gives a sufficient
condition that can be checked separately for each distribution.
If $S_X(t)$ and $S_Y(t)$ are both nonnegative for every $t>0$, then
$\E|X+Y|^p\ge\E|X-Y|^p$ for every $4<p<5$ for which both absolute moments
of the summands are finite. The condition itself is independent of $p$.

\section{Independent sums and compensated jumps}

Throughout the proof of Theorem~\ref{thm:main}, fix $4<p<5$ and $A,B>0$.

\subsection{Equality and inequality constraints}
The equivalence of the two suprema is Proposition~1.1 of \cite{P}.
The following construction will allow us to work with the two equalities.
Given positive deficits $a$ in the $p$th moment and $b$ in the variance,
let $c=(a/b)^{1/(p-2)}$, $\nu=b/c^2$, and choose an integer $N\ge\nu$.
Take $N$ independent variables, each equal to $c$ and to $-c$ with
probability $\nu/(2N)$ each and to zero with the remaining probability.
Their total variance is $\nu c^2=b$ and their total $p$th moment is
$\nu c^p=a$.

Now take any family with $A_{\mathbf X}\le A$ and $B_{\mathbf X}\le B$.
For $0<\kappa<1$ the deficits $a=A-\kappa^p A_{\mathbf X}$ and
$b=B-\kappa^2 B_{\mathbf X}$ are both positive. Adjoin the variables
just constructed independently to $\kappa\mathbf X$, and let $T$ be their
sum. Conditional Jensen gives
\[
 M_p^{=}(A,B)\ \ge\ \E|\kappa S_{\mathbf X}+T|^p
       \ \ge\ \kappa^p\E|S_{\mathbf X}|^p.
\]
Letting $\kappa\uparrow1$ and taking the supremum proves
$M_p^{\le}(A,B)\le M_p^{=}(A,B)$. Every family satisfying both equalities is
also admissible for the inequality constraints, giving the other inequality.

\subsection{An array realizing the lower bound in the limit}
For $r>0$ put $d(r)=m_p(r)/r$ and set $d(0)=1$. In the Poisson series
for $d(r)$ the zero-count term is $e^{-r}r^{p-1}$ and the one-count term
is $e^{-r}|1-r|^p$. For $0<r\le1$ the sum of the terms with $k\ge2$
is bounded by $r\sum_{k\ge2}(k+1)^p/k!$. Thus $d(r)\to1$ as $r\downarrow0$.
On compact intervals of positive rates, factorial decay gives uniform
convergence of the series and continuity of $m_p$ and $d$. In particular
$d(r)>0$ for all $r\ge0$.

Define $a(r)=((A/B)/d(r))^{1/(p-2)}$. For all sufficiently large
integers $n$, the continuous function $r\mapsto nra(r)^2$ is zero at
$r=0$ and exceeds $B$ at $r=n^{-1/2}$, since $a(r)\to c_0$ as $r\downarrow0$.
Choose $0<r_n<n^{-1/2}$ with $nr_na(r_n)^2=B$.
Take $n$ independent copies $X_{n,j}$ of $a(r_n)(\Pi_{r_n}-r_n)$.
Their total variance is exactly $B$, and
\[
 \sum_{j=1}^n\E|X_{n,j}|^p
 =nr_na(r_n)^p d(r_n)=B a(r_n)^{p-2}d(r_n)=A.
\]
By addition of independent Poisson variables their sum has the law of
$a(r_n)(\Pi_{nr_n}-nr_n)$. Here $a(r_n)\to c_0$ and
$nr_n=B/a(r_n)^2\to\lambda$. Continuity of $m_p$ therefore gives
\begin{equation}\label{eq:lower}
 M_p^{=}(A,B)\ \ge\ \lim_{n\to\infty}
   a(r_n)^p m_p(nr_n)=c_0^p m_p(\lambda).
\end{equation}

\subsection{A Poisson comparison}
For a finite positive Borel measure $G$ on $\R$ with finite second and
absolute $p$th moments, let $W_G$ denote a compensated compound Poisson
variable with characteristic function
\begin{equation}\label{eq:jump}
 \E e^{itW_G}
 =\exp\!\left\{\int_{\R}(e^{itx}-1-itx)\,G(dx)\right\}.
\end{equation}
Equivalently, when $G(\R)>0$, take $N\sim\mathrm{Poisson}(G(\R))$
and, independently of $N$, a sequence of independent jumps with common
law $G/G(\R)$. Subtract $\int x\,G(dx)$ from the sum of the first $N$
jumps. This representation gives finite absolute
$p$th moment by conditioning on the count. Mass at zero has no effect.

For the function $f(x)=|x|^p$ we give the one-sided comparison used in
Utev's inequality, as stated in Theorem~A of \cite{P}. Let $X$ be a
centered variable of finite $p$th moment. For any function $h$ for which
the expectation exists put $\Delta_X h(z)=\E[h(z+X)-h(z)]$, and let
$\Delta_X^2$ denote composition of this operator with itself. Since
$f\in C^4(\R)$ and $f^{(4)}(z)=p(p-1)(p-2)(p-3)|z|^{p-4}$,
two applications of Taylor's formula with integral remainder give, for
independent copies $X_1,X_2$ of $X$,
\begin{align}
 \Delta_X^2 f(z)
 &=\E\!\left[X_1^2 X_2^2
   \int_0^1\!\!\int_0^1(1-s)(1-t)
   f^{(4)}(z+sX_1+tX_2)\,ds\,dt\right]\ge0. \label{eq:second-diff}
\end{align}
Indeed, centering allows us to subtract $Xf'(z)$ from the first difference.
Applying this compensated difference in each independent variable gives
\eqref{eq:second-diff}. The absolute integrand is bounded by a constant
times $X_1^2X_2^2(|z|^{p-4}+|X_1|^{p-4}+|X_2|^{p-4})$, which is integrable.

Let $Y$ have finite $p$th moment and let $(X_j)_{j\ge1}$ be independent
copies of $X$. Take a rate-one Poisson process $(N_t)_{t\ge0}$ such that
the process, the sequence $(X_j)_{j\ge1}$ and $Y$ are mutually independent.
Put $T_t=\sum_{j=1}^{N_t}X_j$, with the empty sum equal to zero.
The Poisson series for $h(t)=\E f(Y+T_t)$ gives
\[
 h'(t)=\E\Delta_X f(Y+T_t),\qquad
 h''(t)=\E\Delta_X^2 f(Y+T_t)\ge0 .
\]
To differentiate at finite $t$, including right derivatives at zero, note
that the $k$-jump expectation is bounded by
$(k+1)^{p-1}(\E|Y|^p+k\E|X|^p)$. The same polynomial bound with shifted
indices controls both differentiated series on every bounded rate interval.
Convexity now yields
$h(1)\ge h(0)+h'(0)=\E f(Y+X_1)$.

Apply this comparison to one summand at a time, keeping the rest as
the independent background $Y$. In the final sum each $X_i$ contributes
an independent Poisson number of copies with mean count one. Define
$G(E)=\sum_i\Pr\{X_i\in E\setminus\{0\}\}$ for Borel $E$. Since
$\int x\,G(dx)=\sum_i\E X_i=0$, the final sum has the law
\eqref{eq:jump}. Consequently
\[
 \E f(S_{\mathbf X})\le \E f(W_G),\qquad
 \int x^2\,G(dx)=B_{\mathbf X},\qquad
 \int |x|^p\,G(dx)=A_{\mathbf X}.
\]
We may take an upper bound over all finite positive $G$ satisfying these
last two constraints, with $W_G$ compensated as in \eqref{eq:jump}.
After division of jump sizes by $c_0$ the two normalized constraints are
\begin{equation}\label{eq:normalized}
 \int x^2\,G(dx)=\int |x|^p\,G(dx)=\lambda .
\end{equation}

\section{Attainment and the contact inequality}

If many small jumps accumulate, their limit can have a Gaussian part.
At the other extreme, jumps tending to infinity can carry a positive
$p$th moment even when their contribution to the law converges weakly
to zero. We retain both limits by compactifying the two moment constraints.

\subsection{Compactification of the space of measures}
Give $T=[-\infty,+\infty]$ the topology of the two-point compactification
of $\R$. For finite $x$ put
\[
 D(x)=x^2+|x|^p,\qquad u(x)=\frac{1}{1+|x|^{p-2}},
 \qquad u(-\infty)=u(+\infty)=0 .
\]
For $x\ne0$ finite, $u(x)=x^2/D(x)$ and $1-u(x)=|x|^p/D(x)$.
The measure $\rho(dx)=D(x)G(dx)$ associated with a finite jump measure
in \eqref{eq:normalized} belongs to
\[
 \mathcal K_\lambda=
 \left\{\rho\ge0\text{ on }T:
    \int_T u\,d\rho=\int_T(1-u)\,d\rho=\lambda\right\}.
\]
We take $\rho$ to be a finite nonnegative Borel measure on $T$. Each member
of $\mathcal K_\lambda$ has total mass $2\lambda$.
The set is nonempty since $2\lambda\delta_1$ belongs to it, where
$\delta_x$ is unit mass at $x$. It is weakly compact since $T$ is
compact and $u$ continuous.

For any finite nonnegative measure $\rho$ on $T$, take $Y_\rho$ to have
characteristic function
\[
 \E e^{itY_\rho}=\exp\!\left\{\int_T\psi_t\,d\rho\right\},\qquad
 \psi_t(x)=\frac{e^{itx}-1-itx}{D(x)}\quad(0<|x|<\infty).
\]
The function $\psi_t$ extends continuously to $T$ by
$\psi_t(0)=-t^2/2$ and $\psi_t(\pm\infty)=0$.
Indeed $|e^{iy}-1-iy|\le y^2/2$ gives $|\psi_t|\le t^2/2$, and
at infinity the numerator grows at most linearly in $|x|$ for fixed $t$.
A finite sum of atoms at finite nonzero points defines the law by
\eqref{eq:jump} with $G=D^{-1}\rho$. Every $\rho$ is a weak limit of
such finite atomic parameters of the same total mass, since the finite
nonzero points are dense in $T$. The pointwise limit of the corresponding
characteristic functions is continuous at $t=0$ by the uniform bound on
$\psi_t$. The continuity theorem for characteristic functions thus gives
existence of $Y_\rho$ and weak continuity of its law in $\rho$.
For an ordinary $G$, the variables $Y_{DG}$ and $W_G$ have the same law.

To control expectations under weak convergence, first consider a finite
atomic parameter supported at finite nonzero sites. Its compensated
Poisson sum has mean zero, variance $\int_Tu\,d\rho$, and fourth moment
\begin{equation}\label{eq:fourth}
 \E Y_\rho^4=3\left(\int_T u\,d\rho\right)^2+
             \int_T\frac{x^4}{D(x)}\,\rho(dx).
\end{equation}
For a jump of size $x$ and rate $r$, the second and fourth cumulants
are $rx^2$ and $rx^4$, as follows by expanding
$r(e^{itx}-1-itx)$ at $t=0$. Cumulants add and the fourth centered moment
is the fourth cumulant plus three times the squared variance, which proves
\eqref{eq:fourth}. The last integrand extends to a bounded continuous
function on $T$, equal to zero at $0$ and at the two infinities.
By atomic approximation and lower semicontinuity of the fourth moment,
for every $M<\infty$,
\[
 \sup_{\rho(T)\le M}\E|Y_\rho|^4
 \le 3M^2+M\sup_{0<|x|<\infty}\frac{x^4}{D(x)}.
\]
Consequently all powers of order $0<q<4$ are uniformly integrable
on this parameter set. Passing to the limit in the first two moments
gives $\E Y_\rho=0$ and $\E Y_\rho^2=\int_Tu\,d\rho$ for every $\rho$.

\subsection{A continuous extension of the atomic objective}
Continue to write $f(w)=|w|^p$. For finite nonzero $x$ set
\[
 k_\rho(x)=\frac{1}{D(x)}
    \E\!\left[f(Y_\rho+x)-f(Y_\rho)-xf'(Y_\rho)\right].
\]
Taylor's formula applies to the entire compensated difference inside
this expectation. In particular
\[
 k_\rho(x)=u(x)\int_0^1(1-s)\E f''(Y_\rho+sx)\,ds .
\]
On bounded $x$ the integrand has growth of order $1+|Y_\rho|^{p-2}$.
Since $p-2<4$, weak convergence and the fourth-moment bound imply joint
continuity there, including $x=0$ on setting $k_\rho(0)=\E f''(Y_\rho)/2$.
For large $|x|$ use
\[
 |f(w+x)-f(w)-f(x)|
 \le C(p)\bigl(|w|^{p-1}|x|+|w||x|^{p-1}\bigr),
\]
where $C(p)$ denotes a finite bound depending only on $p$.
This follows by applying the mean value theorem with the argument of
larger modulus as the base point. The term $xf'(w)$ is bounded by
$p|x||w|^{p-1}$. As $p-1<4$, division by $D(x)$ now gives
$k_\rho(x)\to1$ uniformly over $\rho(T)\le M$ as $|x|\to\infty$.
Put $k_\rho(\pm\infty)=1$. Thus $(\rho,x)\mapsto k_\rho(x)$ is continuous
and bounded on the product of $T$ with any weakly compact bounded-mass
set of parameters.

\begin{lemma}\label{lem:variation}
Define
\[
 \mathcal J(\rho)=\int_0^1\int_T k_{s\rho}(x)\,\rho(dx)\,ds .
\]
Then $\mathcal J$ is continuous on each bounded-mass set and satisfies
\begin{equation}\label{eq:segment}
 \mathcal J(\sigma)-\mathcal J(\rho)
 =\int_0^1\int_T k_{(1-t)\rho+t\sigma}(x)\,(\sigma-\rho)(dx)\,dt .
\end{equation}
For every finite nonnegative measure $\rho$ on $T$,
$\E|Y_\rho|^p\le\mathcal J(\rho)<\infty$. Equality holds if $\rho$
is supported on finitely many finite nonzero points.
\end{lemma}

\begin{proof}
First suppose that $\rho,\sigma$ are carried by finitely many finite
nonzero sites $x_1,\ldots,x_l$. Write $W=\sum_j x_j(\Pi_{r_j}^{(j)}-r_j)$
with independent counts of rates $r_j$. Differentiating $\E f(W)$ in
one rate gives
\[
 \partial_{r_j}\E f(W)
 =\E\!\left[f(W+x_j)-f(W)-x_j f'(W)\right].
\]
Indeed, differentiating the Poisson probabilities shifts the count up
by one and subtracts its unshifted contribution. Differentiating the
translation $-r_jx_j$ gives the last term. At rate zero use the right
derivative. On a bounded set of rates the summands and their derivatives
are bounded by polynomial functions of the total count multiplied by
summable factorial weights. This justifies the calculation including
the endpoints of any segment in the nonnegative orthant.

The rate for site $x_j$ in $\rho$ is $\rho(\{x_j\})/D(x_j)$.
Along the segment from zero to $\rho$ the fundamental theorem of calculus
therefore yields $\E f(Y_\rho)=\mathcal J(\rho)$, since $f(0)=0$.
Integrating the same derivative along the segment from $\rho$ to
$\sigma$ gives \eqref{eq:segment} for these two atomic parameters.

Continuity and boundedness of the kernel give continuity of
$\mathcal J$ under weak convergence of parameters. More explicitly,
if $\rho_n\to\rho$ weakly, $k_{s\rho_n}\to k_{s\rho}$ uniformly on $T$
for each $s$, by joint continuity and compactness of $T$. The masses
and the kernels are uniformly bounded, so dominated convergence applies
in $s$. The same argument applies to the two endpoint measures on the
right of \eqref{eq:segment}. Approximating each endpoint by finite
atomic parameters proves the identity in general. Finally, for such
approximants $\rho_n\to\rho$, weak convergence of the laws gives
\[
 \E f(Y_\rho)\le\liminf_n \E f(Y_{\rho_n})
             =\lim_n\mathcal J(\rho_n)=\mathcal J(\rho).
\]
\end{proof}

The inequality in the lemma can be strict. For instance, if
$\rho=m\delta_{+\infty}$, $m>0$, then $Y_\rho=0$ almost surely and
$\mathcal J(\rho)=m$. Maximizing the continuous functional retains the
moment that could otherwise escape to infinity.

\subsection{Where a maximizer can be supported}
\begin{proposition}\label{prop:annulus}
Let $\rho$ maximize $\mathcal J$ on $\mathcal K_\lambda$ and set
$W=Y_\rho$. There are real $a,b$ such that, for every $x\in\R$,
\begin{align}
 K(x)&=\E[f(W+x)-f(W)-xf'(W)],\nonumber\\
 R(x)&=ax^2+b|x|^p-K(x)\ge0. \label{eq:real-majorant}
\end{align}
The support of $\rho$ lies in an annulus
$\{x\in\R:\epsilon\le|x|\le H\}$, for some $0<\epsilon<H<\infty$.
At each point of this support $R$ vanishes, and $R$ is strictly positive
at all sufficiently small nonzero $x$.
\end{proposition}

\begin{proof}
A maximizer exists by compactness and continuity. For $\sigma\in
\mathcal K_\lambda$, the one-sided derivative in the direction
$\sigma-\rho$ in \eqref{eq:segment} is nonpositive. Hence
$\int_T k_\rho\,d\sigma\le\int_T k_\rho\,d\rho$.
Consider the compact convex hull of
$\{(u(x),k_\rho(x)):x\in T\}$ in the plane. Each point of the hull
is a probability barycenter, and every probability barycenter belongs
to the hull. The feasible probabilities $\sigma/(2\lambda)$ give
exactly the points of the hull of abscissa $1/2$. The largest ordinate
therefore occurs at the barycenter of $\rho/(2\lambda)$. The upper
boundary of the hull is concave over $[0,1]$ and has a supporting line
of finite slope at the interior abscissa $1/2$. Writing its ordinate
at $s$ as $as+b(1-s)$ yields
\begin{equation}\label{eq:dual}
 k_\rho(x)\le a u(x)+b(1-u(x))\qquad (x\in T).
\end{equation}
The integral of the continuous nonnegative difference against $\rho$
is zero, so equality holds throughout $\operatorname{supp}\rho$.
For finite $x\ne0$, multiplication by $D(x)$ gives \eqref{eq:real-majorant},
which also holds at zero. At $0$ and $\pm\infty$, \eqref{eq:dual} gives
$a\ge\E f''(W)/2$ and $b\ge1$.

Both endpoint comparisons are strict. To see this at infinity, note that
$f''$ is convex. For $r>0$ Taylor's formula about $r$ and convexity give
\[
 \begin{aligned}
 \frac{f(r+w)+f(r-w)}2 &
 =f(r)+w^2\int_0^1(1-s)\frac{f''(r+sw)+f''(r-sw)}2\,ds
 \\ &\ge f(r)+\tfrac12 w^2 f''(r).
\end{aligned}
\]
Use evenness of $f$ and $\E W^2=\lambda$ to obtain
\[
 \frac{K(r)+K(-r)}{2}
 \ge r^p+\tbinom{p}{2}\lambda r^{p-2}-\E f(W).
\]
The last expectation is finite by Lemma~\ref{lem:variation}.
If $b=1$, \eqref{eq:real-majorant} gives an upper bound $ar^2+r^p$,
which contradicts $p-2>2$ as $r\to\infty$.

At zero use the symmetric Taylor expansion about $W$,
\[
 \frac{K(h)+K(-h)}2
 =\frac{h^2}{2}\E f''(W)+\frac{h^4}{24}\E f^{(4)}(W)
   +O(|h|^p).
\]
The remainder is uniform in the expansion point because
$f^{(4)}$ is a constant multiple of $|w|^{p-4}$, which is globally
Hölder continuous of order $p-4\in(0,1)$. Furthermore
$\E f^{(4)}(W)>0$ since $\E W^2=\lambda>0$. If $a=\E f''(W)/2$,
\eqref{eq:real-majorant} would give, after division of the remaining
terms by $h^4$, $\E f^{(4)}(W)/24\le0$ as $h\to0$. Thus $a>k_\rho(0)$.

The strict gaps at $0$ and $\pm\infty$ in \eqref{eq:dual} persist on
neighborhoods of these points. The contact set, and hence the support
of $\rho$, lies in the claimed annulus. There $D^{-1}\rho$ is an
ordinary finite jump measure. Positivity of the gap in a neighborhood
of zero gives the last assertion.
\end{proof}
\section{One contact on each half-line}\label{sec:contacts}
Three contacts of a nonnegative function supply six interpolation
conditions, since its derivative also vanishes at each contact. For the
difference between the moment kernel and its majorant, the corresponding
divided difference can be related to an integral of one sign.

\begin{lemma}\label{lem:contacts}
Let $4<p<5$, put $f(x)=|x|^p$, and let $W$ be a real random variable
such that $\E|W|^p<\infty$. Suppose $a,b\in\R$ are such that
\[
 R(x)=a x^2+b f(x)
       -\E\bigl[f(W+x)-f(W)-x f'(W)\bigr]\ge0
       \qquad (x\in\R).
\]
If $R$ is positive at some point, then it has at most one zero in
$(0,\infty)$ and at most one zero in $(-\infty,0)$.
\end{lemma}

\begin{proof}
On any compact interval the first two derivatives of $f(W+x)$ are
bounded in absolute value by $C(1+|W|^p)$, with $C$ depending on the
interval and on $p$. Thus $R$ is $C^2$. We have $R(0)=R'(0)=0$, and
$R'(r)=0$ whenever $R(r)=0$, since $r$ is a minimum. Suppose that
$0<c<d$ are zeros. Write $\mathcal D=\{0,c,d\}$ and define the
polynomial $P(z)=\prod_{r\in\mathcal D}(z-r)^2$. The integral
\begin{equation}\label{eq:contact-positive}
 I=\int_{\R}\frac{R(x)}{P(x)}\,dx
\end{equation}
is finite and strictly positive. Indeed, $R(x)=O((x-r)^2)$ near each
$r\in\mathcal D$, and $R(x)/P(x)=O(|x|^{p-6})$ at infinity, where
$p-6<-1$. The integrand is positive on an interval because $R$ is
continuous and positive somewhere.

For a complex-valued function $h$ with a first derivative at each
$r\in\mathcal D$, let $H_h$ denote its Hermite interpolation polynomial
of degree at most five. It satisfies $H_h(r)=h(r)$ and $H'_h(r)=h'(r)$
at the three nodes. These conditions determine $H_h$, since a
polynomial of degree at most five vanishing to order two at all three
nodes is divisible by $P$ and hence is zero. Denote by $\Delta h$ the
coefficient of $z^5$ in $H_h$. This is the order-five divided
difference with nodes $0,0,c,c,d,d$. It is linear in the six data
values and annihilates all polynomials of degree at most four.
In particular, $\Delta R=0$.

Set $\tau=\tan(\pi p/2)>0$ and $g(x)=\operatorname{sgn}(x)|x|^p$,
where $g(0)=0$. For $\Im z>0$, take $z^p=|z|^p e^{ip\arg z}$ with
$0<\arg z<\pi$, and put $F(z)=(1-i\tau)z^p$. For $k=0,1,2$, the
derivative $F^{(k)}$ extends continuously to the closed upper
half-plane, with value zero at the origin and with absolute value at
most a constant depending on $p$ times $|z|^{p-k}$. Its real-axis trace for $k=0$ is
\[
 F(x)=f(x)-i\tau g(x) \qquad (x\in\R),
\]
because $(1-i\tau)e^{i\pi p}=1+i\tau$. Define, with these trace values
in the terms evaluated at $W$,
\[
 \mathcal B(z)=az^2+bF(z)
       -\E\bigl[F(W+z)-F(W)-zF'(W)\bigr].
\]
On compact subsets of the closed upper half-plane the integrand and its
first two derivatives in $z$ are dominated by $C(1+|W|^p)$.
Differentiation under the expectation and dominated convergence give a
holomorphic function on the upper half-plane with two continuous
derivatives up to the real axis. In particular, this holds at a node
$r$ even if $W+r=0$ with positive probability. On the real axis
$\Re\mathcal B(x)=R(x)$. On an upper semicircle of radius $M\ge1$,
$|\mathcal B(z)|\le C(1+M^p)$, by the finite $p$th moment of $W$.

Integrate $\mathcal B/P$ counterclockwise around the upper half-disk
of radius $M>d+1$, with small upper half-disks of radii $\varepsilon$
removed at the three nodes. Along the real axis the contour runs from
$-M$ to $M$, and each indentation is traversed clockwise. Cauchy's
theorem applies after translating the entire contour by $i\eta$ for
$\eta>0$. At fixed $M,\varepsilon$, continuity away from the nodes
then gives zero for the original integral as $\eta\downarrow0$. The integral
over the outer arc is $O(M^{p-5})$ as $M\to\infty$. To evaluate the
inner arcs, put $Q_r(z)=\prod_{s\in\mathcal D,\ s\ne r}(z-s)^2$ and
define
\[
 A_r=\frac{\mathcal B(r)}{Q_r(r)},\qquad
 C_r=\frac{\mathcal B'(r)}{Q_r(r)}
        -\frac{\mathcal B(r)Q'_r(r)}{Q_r(r)^2}.
\]
A first-order Taylor expansion of $\mathcal B/Q_r$ with bounded
second derivative yields, uniformly on the indentation at $r$,
\[
 \frac{\mathcal B(z)}{P(z)}
   =\frac{A_r}{(z-r)^2}+\frac{C_r}{z-r}+O(1).
\]
Since $Q_r(r)>0$ is real and $R(r)=0$, we have $\Re A_r=0$.
Parameterizing the arc by $z-r=\varepsilon e^{i\theta}$, with
$\theta$ decreasing from $\pi$ to $0$, gives the integral
$-2A_r/\varepsilon-i\pi C_r+O(\varepsilon)$. Its real part therefore
tends to $\pi\Im C_r$. Taking real parts of the contour identity,
letting $\varepsilon\downarrow0$ and then $M\to\infty$, and using
the integrability in \eqref{eq:contact-positive}, we obtain
\[
 I=-\pi\,\Im\sum_{r\in\mathcal D} C_r .
\]

Replacing $\mathcal B$ by $H_{\mathcal B}$ preserves $A_r,C_r$ at
every node. The rational function $H_{\mathcal B}/P$ is proper. In
its partial fraction expansion the coefficient of $z^{-1}$ at
infinity is $\sum_r C_r$, as the double-pole terms are $O(z^{-2})$.
Since $P$ is monic of degree six, the same coefficient is
$\Delta\mathcal B$. Substituting the trace of $F$ and using
$\Delta R=0$ now gives
\begin{align*}
 I&=\pi\tau\bigl(b\,\Delta g-\E\,\Delta[g(W+\cdot)]\bigr),\\
 0&=b\,\Delta f-\E\,\Delta[f(W+\cdot)] .
\end{align*}
Here the expectation commutes with $\Delta$ by its finite linear
representation in terms of values and first derivatives.

For a real number $y$, write $y_+=\max\{y,0\}$. Set
$\varphi(x)=g(x)-f(x)=-2(-x)_+^p$. At all three nonnegative nodes
both $\varphi$ and $\varphi'$ vanish, so $\Delta\varphi=0$.
For an arbitrary shift $w\in\R$ we claim that
$\Delta[\varphi(w+\cdot)]\ge0$. In the sense of distributions,
\[
 \varphi^{(5)}(x)=
 \begin{cases}
 2p(p-1)(p-2)(p-3)(p-4)(-x)^{p-5}, & x<0,\\
 0, & x>0.
 \end{cases}
\]
The fourth derivative is continuous through zero, and the displayed
density is locally integrable because $p-5>-1$. In particular the
fifth derivative is a nonnegative distribution. Convolve $\varphi$
with a smooth, nonnegative approximate identity of compact support.
Each resulting smooth function has nonnegative fifth derivative.
For any such function $h$, repeated Rolle's theorem applied to
$h(w+\cdot)-H_{h(w+\cdot)}$, counting the double zeros at $0,c,d$,
gives
$\Delta[h(w+\cdot)]=h^{(5)}(w+\xi)/5!$ for some $\xi\in(0,d)$.
Convolution approximates $\varphi$ and $\varphi'$ uniformly on
compact intervals. Passing to the limit in the six interpolation data
proves the claim.

Subtracting the identity for $f$ from that for $I/(\pi\tau)$ leaves
$I=-\pi\tau\,\E\,\Delta[\varphi(W+\cdot)]\le0$, contradicting
\eqref{eq:contact-positive}. This excludes two positive zeros.
Evenness of $f$ and oddness of $f'$ identify $R(-x)$ with the same
expression at $x$ for the variable $-W$. Applying the positive-zero
conclusion to $-W$ excludes two negative zeros as well.
\end{proof}
\section{Comparing the moments of a sum and a difference}

For $r>0$ let $\log_+ r=\max\{\log r,0\}$ and write $v_+=\max\{v,0\}$
for real $v$. For a centered real variable $X$ of finite $p$th moment
define
\[
 S_X(t)=\E\bigl[X\log_+(|X|/t)\bigr],\qquad t>0,
\]
where the integrand at $X=0$ is set equal to zero. This expectation
exists since $|x|\log_+(|x|/t)$ grows more slowly than $|x|^p$ at
infinity. We compare the two possible signs of an independent summand
through this transform.

\begin{lemma}\label{lem:orientation}
Let $4<p<5$ and let $X,Y$ be independent centered real variables with
finite $p$th moments. Define for $u,v\in\R$
\[
 J(u,v)=\frac{(e^u+e^v)^p-|e^u-e^v|^p}{e^{u+v}},\qquad
 H(u,v)=\frac{\partial^4 J}{\partial u^2\partial v^2}(u,v).
\]
Then $H$ is continuous and strictly positive on $\R^2$ and
\begin{equation}\label{eq:orientation}
 \E|X+Y|^p-\E|X-Y|^p
 =\int_{\R^2} H(a,b)\, S_X(e^a)S_Y(e^b)\,da\,db .
\end{equation}
In particular, the left side is strictly positive if both transforms
are nonnegative everywhere and each is positive on some open interval.
\end{lemma}

\begin{proof}
The kernel is chosen so that for all nonzero $x,y$,
\[
 |x+y|^p-|x-y|^p=xy\,J(\log|x|,\log|y|).
\]
Reflection in either argument reverses the sign, so it suffices to
verify this identity at positive arguments. For $u>v$ the binomial
series in $e^{v-u}$ gives
\[
 J(u,v)=2\sum_{j\ge0}\binom p{2j+1}
           e^{(p-2-2j)u+2jv}.
\]
All these odd binomial coefficients are positive. For odd orders at
least seven the factors after $p-4$ are negative and occur in even
number. On compact subsets of $u>v$ the ratio $e^{v-u}$ is bounded
away from one, which permits termwise differentiation four times.
A term acquires the nonnegative factor $(p-2-2j)^2(2j)^2$. Taking just
the $j=1$ term gives
\[
 H(u,v)\ge 8\binom p3(p-4)^2 e^{(p-4)u+2v}>0 .
\]
Symmetry gives positivity when $v>u$. Since $x\mapsto |x|^p$ is $C^4$
for $p>4$, the quotient defining $J$ is $C^4$ across $u=v$. Taking
the limit in this lower bound also gives strict positivity there.

To recover $J$ from $H$, set
$L(u,v)=J(u,v)-2p(e^{(p-2)u}+e^{(p-2)v})$.
For fixed $u$, as $v\to-\infty$, both $L_{uu}$ and $L_{uuv}$ are
$O(e^{2v})$. In fact the $j=0$ term cancels in $L_{uu}$ and the
remaining series starts with $e^{2v}$. For fixed $v$, as
$u\to-\infty$, the reflected series gives $L,L_u=O(e^{2u})$, using
$p-2>2$ for the remaining one-variable term. Integrating twice first
in the second variable and then in the first gives
\begin{align*}
 L_{uu}(u,v)&=\int_{-\infty}^v (v-b) H(u,b)\,db,\\
 L(u,v)&=\int_{\R^2}(u-a)_+(v-b)_+ H(a,b)\,da\,db .
\end{align*}
The decay just proved removes the integration constants. All the
integrands in this successive integration are nonnegative, so Tonelli's
theorem applies.

Define a finite signed measure $\mu_X$ by
$\mu_X(E)=\E[X\,\mathbf 1_{\{X\ne0,\,\log|X|\in E\}}]$ for Borel
$E\subset\R$, and define $\mu_Y$ in the same way. Centering gives
$\mu_X(\R)=\mu_Y(\R)=0$, and
\[
 S_X(e^a)=\int_\R (u-a)_+\,\mu_X(du).
\]
The last integral is absolutely convergent, as is its counterpart for $Y$.
For $e^u\ge e^v$, the mean value theorem applied between $e^u-e^v$
and $e^u+e^v$ gives $J(u,v)\le 2^p p\, e^{(p-2)u}$. Symmetry and the
representation of $L$ give for all $u,v$
\[
 0\le L(u,v)\le J(u,v)\le 2^p p\,\bigl(e^{(p-2)u}+e^{(p-2)v}\bigr).
\]
The right side is integrable against
$|\mu_X|(du)|\mu_Y|(dv)$, since its integral is at most $2^p p$ times
\[
 \E|X|^{p-1}\E|Y|+\E|X|\E|Y|^{p-1}.
\]
This is also an absolute-integrability bound for interchanging the
nonnegative kernel representation of $L$ with the two signed measures.
Independence identifies the left side of \eqref{eq:orientation} with
$\iint J\,d\mu_X\,d\mu_Y$, since samples with $XY=0$ give zero.
The two one-variable terms in $J-L$ integrate to zero by centering.
Fubini's theorem and the transform formula now prove \eqref{eq:orientation}.
When the stated strictness conditions hold, its integrand is positive
on the rectangle formed by the logarithms of the two open intervals.
\end{proof}
\section{The logarithmic moment of a centered Poisson law}
\label{pois:section}

Let $\lambda>0$ and $Z=\Pi_\lambda-\lambda$. The sign of its
logarithmic moment $S_Z(t)=\E[Z\log_+(|Z|/t)]$ admits an estimate
independent of $p$. Write
$q_n=e^{-\lambda}\lambda^n/n!$ for integers $n\ge0$ and $q_n=0$
for negative integers.

\begin{theorem}\label{thm:poisson-log}
For every $\lambda>0$ and $t>0$, $S_Z(t)\ge0$.  If $t>\lambda$,
then $S_Z(t)>0$.
\end{theorem}

For $t>\lambda$, every negative value of $Z$ has modulus less than $t$
and $\mathbb P(Z>t)>0$, giving strict positivity. For the remaining
thresholds we use Poisson summation by parts. For every $\lambda>0$ and
every $g$ for which the expectations below are absolutely convergent,
shifting the index in $nq_n=\lambda q_{n-1}$ gives
\begin{equation}\label{pois:shift}
 \E[Zg(Z)]=\lambda\E[g(Z+1)-g(Z)].
\end{equation}

\subsection{Intensities at most one}
For $0<\lambda\le1$, the sole negative value of $Z$ is $-\lambda$.
Centering gives $c=\E[Z;Z>0]=\lambda q_0$.  Let $U$ have the
probability law defined by
\[
 \E h(U)=c^{-1}\E[Z h(\log Z);Z>0].
\]
For $s=\log t$, Jensen's inequality gives
\[
  c^{-1}S_Z(t)
   =\E(U-s)_+-(\log\lambda-s)_+
   \ge (\E U-s)_+-(\log\lambda-s)_+ .
\]
It suffices that $c(\E U-\log\lambda)=\E[Z\log|Z|]\ge0$, with
$0\log0=0$.  When $\lambda\le1/2$ or $\lambda=1$, every positive
value of $Z$ is at least $\lambda$, so $U\ge\log\lambda$.

It remains to consider $1/2<\lambda<1$.
Take $g(x)=\log|x|$ in \eqref{pois:shift}. The lattice stays a positive distance from
zero, and the Poisson tails give absolute convergence.  Write
$b=1-\lambda$.  The terms with counts $n=0,1,2$ give
\begin{align*}
 \frac{\E[Z\log|Z|]}{\lambda q_0}
 &\ge \log\frac{b}{\lambda}
       +\lambda\log\frac{2-\lambda}{b}
       +\frac{\lambda^2}{2}\log\frac{3-\lambda}{2-\lambda}\\
 &=b\log b-\log\lambda+\lambda\log(1+b)
       +\frac{\lambda^2}{2}\log\frac{3-\lambda}{2-\lambda}.
\end{align*}
Each discarded logarithm is positive.  Since $-\log\lambda\ge b$
and $\log(1+b)\ge b/(1+b)$, the first three terms on the last line
are at least $b(\log b+4/3)$, using $\lambda/(1+b)\ge1/3$.
For $b\ge1/3$ this is positive because $e^{4/3}>3$.  For
$0<b\le1/3$, the minimum of $x(\log x+4/3)$ over $x>0$ is
$-e^{-7/3}$.  In this case $\lambda\ge2/3$, and the last term is at
least $(2/9)\log(7/4)>e^{-7/3}$.  Indeed,
$\log x\ge2(x-1)/(x+1)$ for $x\ge1$ by differentiation, giving
$(2/9)\log(7/4)\ge4/33$, while
$\sum_{j=0}^4(7/3)^j/j!>33/4$.  This proves the bound up to
$\lambda=1$.

\subsection{Thresholds on the positive lattice}
For all $\lambda>0$,
\[
 S_Z(e^s)=\sum_{n\ge0,\,n\ne\lambda}
       (n-\lambda)q_n\bigl(\log|n-\lambda|-s\bigr)_+ .
\]
This series converges locally uniformly in $s$.  The knots
$\log|n-\lambda|$ form a locally finite set, and the slope of the
sum jumps by $(n-\lambda)q_n$ at each such knot, with coincident
jumps added.  Below the smallest knot the slope is zero by
centering.  Until the first knot from a positive value of $Z$,
all jumps of slope are nonpositive.  Between successive knots from
positive values, the same sign gives concavity.  Hence it suffices
to check $S_Z(t)\ge0$ at the positive lattice points
$t=n-\lambda>0$.

Fix $t>0$ and define $g(x)=\log_+(|x|/t)$ with $g(0)=0$.
This function is Lipschitz with constant $1/t$.  Its almost
everywhere derivative equals $1/x$ on $|x|>t$ and zero on $|x|<t$.
If $U_0$ is uniform on $[0,1]$ and independent of $Z$, then
$\E[g(Z+1)-g(Z)]=\E g'(Z+U_0)$, by absolute continuity and the
derivative bound.  The density of $Z+U_0$ at $v$ is
$q_{\lfloor\lambda+v\rfloor}$ almost everywhere.  Integrating over
the two tails and using \eqref{pois:shift} gives
\begin{equation}\label{pois:integral}
 S_Z(t)=\lambda\int_t^\infty
     (q_{\lfloor\lambda+v\rfloor}-q_{\lfloor\lambda-v\rfloor})
       \frac{dv}{v}.
\end{equation}
The two integrals converge separately since $1/v\le1/t$ on the
range of integration.

Let $v=n-\lambda>0$ be a left endpoint of a unit interval in
\eqref{pois:integral}, starting at a positive lattice point.  Use the
fractional part notation $\{x\}=x-\lfloor x\rfloor$ and set
\begin{gather*}
 r=\{2\lambda\},\qquad j=\lfloor2\lambda\rfloor-n,\qquad
 d=n-j=2v+r,\\
 w(v)=\log(1+1/v),\qquad H(v,r)=\frac{\log(1+r/v)}{w(v)}.
\end{gather*}
On $[v,v+1)$ the upper index $\lfloor\lambda+\cdot\rfloor$
equals $n$.  The lower index equals $j$ on a subinterval of length
$r$ at the left and $j-1$ on the remainder, apart from endpoints.
Thus the contribution of that unit interval is
\begin{equation}\label{pois:unit}
 C(v)=\lambda w(v)\{q_n-H(v,r)q_j-(1-H(v,r))q_{j-1}\}.
\end{equation}
In particular, $C(v)=\lambda w(v)q_n>0$ when $j<0$.  Define
\[
 E(v,r)=(v+r)(H(v,r)-r)-\tfrac12r(1-r).
\]
If $j\ge0$, also set $V=d(d^2-1)/(24n^2)$.  We claim
\begin{equation}\label{pois:gain-loss}
 C(v)\ge q_j w(v)(\lambda V-E(v,r)).
\end{equation}
Indeed the $d$ integers $j+1,\ldots,n$ have mean
$\mu=\lambda+(1-r)/2$ and mean square deviation $(d^2-1)/12$.
On $[j+1,n]$ one has $(\log x)''\le-1/n^2$, so that
$\log i\le\log\mu+(i-\mu)/\mu-(i-\mu)^2/(2n^2)$.  Summing
yields
\[
 \log\frac{q_n}{q_j}
 =d\log\lambda-\sum_{i=j+1}^n\log i
 \ge -d\log\bigl(1+(1-r)/(2\lambda)\bigr)+V
 \ge -\frac{d(1-r)}{2\lambda}+V .
\]
Using $e^x\ge1+x$ and
$q_{j-1}/q_j=j/\lambda=1-(v+r)/\lambda$ (also for $j=0$), the
right side of \eqref{pois:unit}, divided by $q_j w(v)$, is at least
\[
 \lambda V-\tfrac12 d(1-r)+(1-H(v,r))(v+r)
 =\lambda V-E(v,r).
\]

\subsection{A summable bound for the losses}
For $v>0$ put $D_{\log}(v)=(2v+1)w(v)-2$.  We prove
\begin{equation}\label{pois:loss-point}
 [w(v)E(v,r)]_+\le \tfrac12 r(1-r)D_{\log}(v).
\end{equation}
Put $h=1-r$ and $s=1/(1+v)$.  Since $w(v)=-\log(1-s)$, direct
substitution gives
\begin{equation}
 w(v)E(v,r)=(s^{-1}-h)\log(1-hs)
  -h\bigl(s^{-1}-(1+h)/2\bigr)\log(1-s).
\tag{A}\end{equation}
The constant term of the logarithmic series cancels.  For
$\ell\ge1$ the coefficient of $s^\ell$ is
\[
 \frac{h\{2h^\ell+\ell-1-(\ell+1)h\}}{2\ell(\ell+1)}
 \le \frac{h(1-h)(\ell-1)}{2\ell(\ell+1)},
\]
since $h^\ell\le h$.  On the other hand,
$D_{\log}(v)=-(2s^{-1}-1)\log(1-s)-2$ has zero constant term and
coefficient $(\ell-1)/(\ell(\ell+1))$ at $s^\ell$.  Both series
converge absolutely for $0<s<1$, and $D_{\log}(v)\ge0$.  This proves
\eqref{pois:loss-point} even when $E(v,r)<0$.

For $z=1/(2v+1)$ the identity
$w(v)=\log((1+z)/(1-z))$ gives
\[ D_{\log}(v)=2\sum_{\ell\ge1} z^{2\ell}/(2\ell+1). \]
Bounding all denominators below by $3$, or keeping the first term
and bounding the rest below by $5$, yields respectively
\begin{equation}\label{pois:D-bounds}
 D_{\log}(v)\le\frac{1}{6v(v+1)},\qquad
 D_{\log}(v)\le\frac{1}{10v(v+1)}+\frac{4}{15(2v+1)^2}.
\end{equation}
Here $\sum_{\ell\ge1}z^{2\ell}=1/(4v(v+1))$.

The first positive lattice point is
$t_0=\lfloor\lambda\rfloor+1-\lambda\in(0,1]$, and
$r=\{-2t_0\}$.  Let
\[
 \mathcal L(t_0)=\sum_{k=0}^\infty
   [w(t_0+k) E(t_0+k,r)]_+ .
\]
The first inequality in \eqref{pois:D-bounds} and
$1/(v(v+1))=1/v-1/(v+1)$ give
\[
 \mathcal L(t_0)\le\frac{r(1-r)}{12t_0}.
\]
Consequently $\mathcal L(t_0)\le1/24$ if $t_0\ge1/2$.  If
$1/4\le t_0\le1/2$, then $r=1-2t_0$, so
$\mathcal L(t_0)\le(1-2t_0)/6\le1/12$.
For a uniform bound when $v=t_0<1/2$, the second inequality in
\eqref{pois:D-bounds} implies
\[
 [w(v)E(v,r)]_+\le
 \frac{1-2v}{10(1+v)}+\frac{4v(1-2v)}{15(1+2v)^2}
 \le\frac1{10}.
\]
The last step follows by multiplying
$8(1-2v)(1+v)\le9(1+2v)^2$ by positive factors.  The terms from
$v=t_0+1$ onward sum to at most $r(1-r)/(12(t_0+1))\le1/48$.
In particular, the bounds used below are
\begin{equation}\label{pois:loss-total}
 \mathcal L(t_0)\le
 \begin{cases}
  1/24 & (1/2\le t_0\le1),\\
  1/12 & (1/4\le t_0<1/2),
 \end{cases}
 \qquad
 \mathcal L(t_0)\le29/240<1/8\quad(0<t_0\le1).
\end{equation}

For $v\ge1$ and $j\ge0$, we have $n\le2\lambda$, $d\ge2v$
and $d^2-1\ge3v^2$.  Hence $\lambda V\ge v^3/(16\lambda)$.
Also $w(v)\ge1/(v+1)$, by integration of $1/x$ over $[v,v+1]$.
From \eqref{pois:loss-point} and \eqref{pois:D-bounds},
$[w(v)E(v,r)]_+\le1/(48v(v+1))$.  Thus \eqref{pois:gain-loss}
implies that $C(v)\ge0$ whenever
\begin{equation}\label{pois:outer}
 v\ge1,\qquad v^4\ge\lambda/3.
\end{equation}
This conclusion also holds when $j<0$ by \eqref{pois:unit}.
If a starting point satisfies \eqref{pois:outer}, every subsequent
point satisfies it as well, so its entire tail is nonnegative.

\subsection{The finite comparison for \texorpdfstring{$1\le\lambda<144$}{1 <= lambda < 144}}
Write $m=\lfloor\lambda\rfloor$ and $\theta=\lambda-m$.  If
$t=J-\theta$ is a positive lattice point, then $J$ is a positive
integer.  Suppose $t$ fails \eqref{pois:outer}.  For $m\le47$ one
must have $J\le2$, since $J\ge3$ implies $t>2$ and
$\lambda/3<16$.  For $48\le m\le143$ one must have $J\le3$, since
$J\ge4$ gives $t>3$ and $\lambda/3<48$.

We compare a few positive terms in the tail $v=t,t+1,\ldots$
with the total possible loss.  The ratios $q_{n+1}/q_n=\lambda/(n+1)$
show that $q_m$ is a largest atom.  After division by $q_m$,
\eqref{pois:gain-loss} bounds each contribution with $j\ge0$
below by the gain $(q_j/q_m)w(v)\lambda V$ minus the loss
$[w(v)E(v,r)]_+$.  The contribution with $j<0$ is the gain
$(q_n/q_m)\lambda w(v)$ with zero loss.  All gains are
nonnegative, and the sum of all losses from any starting point is
at most $\mathcal L(1-\theta)$.

To obtain rational lower bounds, fix an integer range $M\le m\le N$
and an interval $a\le\theta<b$ on which $e=\lfloor2\theta\rfloor$
is constant.  For $n=m+k$ write $v=k-\theta$, $j=m-k+e$,
$d=2k-e$, and $h=k-e$.  If $0\le h\le M$, then $j\ge0$.  In
this case
\[
 \frac{q_j}{q_m}=\prod_{i=0}^{h-1}\frac{m-i}{m+\theta}
       \ge\prod_{i=0}^{h-1}\frac{M-i}{M+b}.
\]
Indeed the factors decrease as $\theta$ increases and
$(m-i)/(m+b)$ increases with $m$.  Also $w(v)\ge1/(k+1-a)$.
For the nonsingleton ranges used here $k\le M$, and the
derivative of $(x+a)/(x+k)^2$ is
$(k-x-2a)/(x+k)^3\le0$ for $x\ge M$.  For $M=N$, no
monotonicity is needed.  Thus a lower bound for the gain is
\begin{equation}\label{pois:gain-one}
 G_k=\left(\prod_{i=0}^{h-1}\frac{M-i}{M+b}\right)
       \frac{(N+a)d(d^2-1)}{24(N+k)^2(k+1-a)}.
\end{equation}
Every entry below with $h>M$ occurs in a singleton range $M=N=m$,
so $j<0$.  The ratio
$q_{m+k}/q_m=(m+\theta)^k/\prod_{i=1}^k(m+i)$ gives the gain bound
\begin{equation}\label{pois:gain-two}
 G_k=\frac{(m+a)^{k+1}}{(k+1-a)\prod_{i=1}^k(m+i)}.
\end{equation}

The intervals used here have endpoints in quarters. Set
$\alpha=4a$ and $\beta=4b$, both integers.  Clearing the denominators in
\eqref{pois:gain-one} gives $G_k=P/Q$, where
\[
 \begin{split}
 P&=4^h\!\left(\prod_{i=0}^{h-1}(M-i)\right)
          (4N+\alpha)d(d^2-1),\\
 Q&=24(4M+\beta)^h(N+k)^2(4k+4-\alpha).
 \end{split}
\]
In \eqref{pois:gain-two} the pair is
\[
 P=(4m+\alpha)^{k+1},\qquad
 Q=4^k(4k+4-\alpha)\prod_{i=1}^k(m+i).
\]
Each entry is the quotient in integer division of $1000P$ by $Q$.
For instance take $m=1$ and $1/2\le\theta<3/4$.  At $k=2$,
$h=1$ and $d=3$, so \eqref{pois:gain-one} gives
$G_2=(4/7)(1/15)=4/105$.  At $k=3$ we have $j=-1$ and
\eqref{pois:gain-two} gives
$G_3=(3/2)^4/((7/2)\cdot2\cdot3\cdot4)=27/448$.
Thus the two quotients are $38$ and $60$, and the sum of the gains
is at least $98/1000$.

Set $k_0=2$ if $m\le47$ and $k_0=3$ otherwise.  The preceding bound on $J$ shows
that every listed index $k\ge k_0$ occurs in the tail under
consideration.  Put $\ell_k=\lfloor1000G_k\rfloor$ for each
retained index. The entries in each row correspond to consecutive
indices beginning at $k_0$.
\begin{table}[htbp]
\centering
\caption{Integer lower bounds for the unit-interval gains, in
thousandths of $q_m$.}
\label{pois:gain-table}
\small
\begin{tabular}{@{}cccl r@{}}
\toprule
$[M,N]$ & $[a,b)$ & $k_0$ & $\ell_{k_0},\ell_{k_0+1},\ldots$
   & $\sum_k\ell_k$\\
\midrule
$[1,1]$ & $[0,1/2)$   & 2 & 55                 & 55\\
        & $[1/2,3/4)$ & 2 & 38, 60             & 98\\
        & $[3/4,1)$   & 2 & 43, 120            & 163\\
$[2,2]$ & $[0,1/2)$   & 2 & 33, 66             & 99\\
        & $[1/2,1)$   & 2 & 41, 31, 60         & 132\\
$[3,3]$ & $[0,1/2)$   & 2 & 48                 & 48\\
        & $[1/2,1)$   & 2 & 42, 52, 20, 49     & 163\\
$[4,4]$ & $[0,1/2)$   & 2 & 54                 & 54\\
        & $[1/2,1)$   & 2 & 40, 62, 42         & 144\\
$[5,9]$ & $[0,1/2)$   & 2 & 40, 49             & 89\\
        & $[1/2,1)$   & 2 & 26, 52, 48, 24     & 150\\
$[10,22]$ & $[0,1/2)$ & 2 & 25, 47             & 72\\
        & $[1/2,1)$   & 2 & 14, 38, 56, 57     & 165\\
$[23,47]$ & $[0,1/2)$ & 2 & 14, 33             & 47\\
        & $[1/2,1)$   & 2 & 7, 23, 43, 61      & 134\\
$[48,143]$ & $[0,1/2)$ & 3 & 13, 23, 34        & 70\\
        & $[1/2,1)$   & 3 & 9, 18, 28, 39, 49  & 143\\
\bottomrule
\end{tabular}
\end{table}

For $\theta<1/2$, the smallest row sum in Table~\ref{pois:gain-table}
is $47$, and
$47/1000>1/24\ge\mathcal L(1-\theta)$ by \eqref{pois:loss-total}.
For $m=1$ and $1/2\le\theta<3/4$ the lower bound
$98/1000>1/12$ suffices, since $1/4<1-\theta\le1/2$.
Every other row with $\theta\ge1/2$ has sum at least $132$, and
$132/1000>1/8>\mathcal L(1-\theta)$.  Summing
\eqref{pois:unit} in \eqref{pois:integral} now proves the assertion
for all starting points in this intensity range.

\subsection{Intensities at least 144}
Set $\sigma=\sqrt\lambda\ge12$ and $m=\lfloor\lambda\rfloor$.
If the starting point $t$ is at least $\sigma$, then it satisfies
\eqref{pois:outer}.  For a starting point $t<\sigma$, the interval
$[\sigma,3\sigma/2]$ contains the six left endpoints
$v_0,v_0+1,\ldots,v_0+5$, where
$v_0=t+\lceil\sigma-t\rceil$.  Indeed,
$\sigma\le v_0<\sigma+1$ and $\sigma+6\le3\sigma/2$.

For each of these $v$ one has $j=\lambda-v-r\ge0$ and
$n=\lambda+v\le9\lambda/8$, because $3\sigma/2\le\lambda/8$.
The bounds $d\ge2v$, $d^2-1\ge3v^2$ and $v\ge12$ give
\[
 \lambda V\ge\frac{16v^3}{81\lambda}\ge\frac{v^3}{6\lambda},
 \qquad w(v)\ge\frac{1}{v+1}\ge\frac{12}{13v}.
\]
To compare $q_j$ with $q_m$, note that $i>\lambda-v$ for
$j<i\le m$.  Since $x\mapsto\lambda-x$ is decreasing and
nonnegative on $[j,m]$,
\begin{align*}
 \log\frac{q_m}{q_j}
 &=\sum_{i=j+1}^m\log\frac{\lambda}{i}
 \le\frac{1}{\lambda-v}\sum_{i=j+1}^m(\lambda-i)
 \le\frac{1}{\lambda-v}\int_j^\lambda(\lambda-x)\,dx\\
 &=\frac{(v+r)^2}{2(\lambda-v)}
 \le\frac{(3/2+1/\sigma)^2}{2(1-3/(2\sigma))}
 \le\frac{361}{252}<\frac32<\log5.
\end{align*}
For the last inequality the first two terms of the logarithmic series
give $\log5>2(2/3+8/81)=124/81>3/2$.
Thus $q_j>q_m/5$.  Each of the six endpoints contributes a gain
$q_jw(v)\lambda V\ge 2q_m v^2/(65\lambda)\ge2q_m/65$.
The losses from the whole tail are at most
$q_m\mathcal L(1-\{\lambda\})<q_m/8$ by \eqref{pois:loss-total}.
Since $12/65>1/8$, the six gains already cover the entire loss.
This proves the assertion at every positive lattice point and
therefore at every threshold, completing the proof of
Theorem~\ref{thm:poisson-log}.

\section{The extremal jump measure and the sharp constant}

\begin{proof}[Proof of Theorem~\ref{thm:main}]
Fix the normalized moment constraints \eqref{eq:normalized}. Let $\rho$ be any
maximizer of $\mathcal J$ on $\mathcal K_\lambda$. By
Proposition~\ref{prop:annulus}, its support lies in a compact subset of
$\R\setminus\{0\}$.
At every support point the nonnegative function $R$ constructed there
vanishes. It is positive near zero for $x\ne0$.
Lemma~\ref{lem:contacts} leaves at most one support point on either
open half-line. Hence $\rho$ comes from a finite atomic $G$, and its
relaxed objective equals $\E|W_G|^p$ by Lemma~\ref{lem:variation}.

Suppose $G=\alpha\delta_a+\beta\delta_{-b}$ for $a,b,\alpha,\beta>0$.
Take independent
$X=a(\Pi_\alpha-\alpha)$ and $Y=b(\Pi_\beta-\beta)$. Then $W_G$
has the law of $X-Y$. The logarithmic transform of a positive multiple
obeys \mbox{$S_{cZ}(t)=cS_Z(t/c)$} for $c>0$. By Theorem~\ref{thm:poisson-log},
both transforms are nonnegative everywhere and each is strictly positive
on an open interval. Lemma~\ref{lem:orientation} gives
\[
 \E|X+Y|^p>\E|X-Y|^p.
\]
The variable $X+Y$ corresponds to the finite atomic measure
$\alpha\delta_a+\beta\delta_b$, with the same two moments. Its
relaxed and ordinary objectives again agree. This contradicts maximality.

The only remaining possibility is a single nonzero site $c$ of mass
$\eta>0$. The equations $\eta c^2=\eta|c|^p=\lambda$ force $|c|=1$
and $\eta=\lambda$. Both measures $\lambda\delta_{1}$ and
$\lambda\delta_{-1}$ give $m_p(\lambda)$. For any finite jump measure
$G$ satisfying \eqref{eq:normalized}, Lemma~\ref{lem:variation} gives
\[
 \E|W_G|^p=\E|Y_{DG}|^p\le\mathcal J(DG)
 \le\max_{\rho\in\mathcal K_\lambda}\mathcal J(\rho)=m_p(\lambda).
\]
If $\E|W_G|^p=m_p(\lambda)$, then $DG$ is a maximizer, so
$DG=2\lambda\delta_1$ or $DG=2\lambda\delta_{-1}$.
Since $D(\pm1)=2$ and $D$ vanishes only at zero, this determines $G$
up to mass at zero.
Restoring the scale, the maximizing jump measures are exactly
$\lambda\delta_{c_0}$ and $\lambda\delta_{-c_0}$ up to mass at zero.
The upper bound for independent sums, the lower bound \eqref{eq:lower},
and the equivalence of the two sets of constraints give \eqref{eq:main}.

Finally put $D_*=\max\{A_{\mathbf X},B_{\mathbf X}^{p/2}\}$ for an
arbitrary family. If $D_*=0$ every summand vanishes almost surely.
Otherwise the variables $D_*^{-1/p}X_i$ satisfy both moment constraints with $A=B=1$ in the inequality form.
Equation~\eqref{eq:main} with $A=B=1$ gives
$\E|S_{\mathbf X}|^p\le D_* m_p(1)$. The families constructed in
\eqref{eq:lower} for $A=B=1$ give moments tending to $m_p(1)$ and
have $D_*=1$ in every row. This proves sharpness.
\end{proof}

The extremizers classified above are jump measures. Under the equality constraints with $A,B>0$, each finite family has at least one nondegenerate
summand $X$. On the event $X_1X_2\ne0$ in \eqref{eq:second-diff},
$z+sX_1+tX_2$ vanishes on at most a line in the integration square.
Thus $\Delta_X^2 f(z)>0$ for every $z$, and replacement of this summand
in the Poisson comparison gives strict increase. Thus no finite family attains the supremum in \eqref{eq:main}
under the equality constraints.

\end{document}